\documentclass[11pt,reqno]{amsart}
\usepackage[T1]{fontenc}
\usepackage{lmodern,amssymb,microtype}
\usepackage[letterpaper,textwidth=6.3in,textheight=9in,centering]{geometry}
\usepackage[hidelinks,pdfauthor={Yanlu Lian, Senlin Wu, and Fei Xue},
  pdftitle={Cube sections and the asymptotics of covering functionals}]{hyperref}

\newtheorem{theorem}{Theorem}[section]
\newtheorem{lemma}[theorem]{Lemma}
\newtheorem{proposition}[theorem]{Proposition}
\newtheorem{corollary}[theorem]{Corollary}
\theoremstyle{definition}
\newtheorem{example}[theorem]{Example}
\numberwithin{equation}{section}
\DeclareMathOperator{\Var}{Var}
\newcommand{\K}{\mathcal K}
\newcommand{\one}{\mathbf 1}
\newcommand{\R}{\mathbb R}
\newcommand{\E}{\mathbb E}
\newcommand{\eps}{\varepsilon}
\begin{document}
\title[Cube sections and covering functionals]{Cube sections and the asymptotics\\
  of covering functionals}

\author{Yanlu Lian}
\address{School of Mathematics, Hangzhou Normal University, Hangzhou 311121, China}
\email{yllian@hznu.edu.cn}

\author{Senlin Wu}
\address{School of Mathematics, North University of China, Taiyuan 030051, China}
\email{wusenlin@nuc.edu.cn}

\author{Fei Xue}
\address{School of Mathematical Sciences, Nanjing Normal University, Nanjing 210046, China}
\email{05429@njnu.edu.cn}


\begin{abstract}
For a convex body $K$ in $\R^n$, let $\Gamma_m(K)$ be the least $\gamma>0$
such that $K$ can be covered by $m$ translates of $\gamma K$.
We prove that the maximum of $\Gamma_{2^n}(K)$ over all such $K$
tends to one as $n\to\infty$, as suspected by Zong. For the cube sections
$D_n=[-1,1]^{n+1}\cap(1,\ldots,1)^\perp$ we obtain
\begin{displaymath}
  \Gamma_{2^n}(D_n)=1-\frac{\Phi^{-1}(3/4)}{\sqrt n}+O(n^{-1}),
\end{displaymath}
where $\Phi$ is the standard normal distribution function. More generally, we use binomial sums to determine the first-order term of $1-\Gamma_m(D_n)$ uniformly for $m/2^{n+1}$ in each compact subinterval of $(0,1)$. For $k=\lfloor(n+1)/2\rfloor$, the least $m$ for which $\Gamma_m(D_n)<1$
is $\binom{n+1}{k}$, and for this $m$ we have $\Gamma_m(D_n)=(n+1)/(2k+2)$.

Fix $0<\gamma<1$. Let $h_n(\gamma)$ be the least integer $m$ such that
every convex body $K$ in $\R^n$ can be covered by $m$ translates of
$\gamma K$. Define $h_n$ by replacing $\gamma K$ by the interior of $K$.
Using Cartesian products of cube sections, we construct for each sufficiently
large $n$ a centrally symmetric $n$-polytope $P$ for which at least
$(2+\delta_\gamma)^n$ translates of $\gamma P$ are needed to cover $P$.
Here $\delta_\gamma>0$ depends only on $\gamma$. Combining the resulting
lower bound for $h_n(\gamma)$ with the upper bound for $h_n$ in Gorodzha's preprint, we obtain
\begin{displaymath}
  \liminf_{n\to\infty}\left(\frac{h_n(\gamma)}{h_n}\right)^{1/n}>1.
\end{displaymath}
Thus, in answer to a question of Nasz\'odi, no fixed $\gamma\in(0,1)$ satisfies $h_n(\gamma)=h_n$ for every $n$.
\end{abstract}
\maketitle

\section{Introduction}\label{sec:intro}

Let $\K^n$ denote the family of convex bodies in $\R^n$, i.e., compact
convex sets with nonempty interior. For $K\in\K^n$ consider the least
$\gamma>0$ for which $2^n$ translates of $\gamma K$ cover $K$. How does
the maximum of this ratio over $\K^n$ depend on $n$?

For each positive integer $m$ put $[m]=\{1,\ldots,m\}$ and
$\overline{[m]}=[m]\cup\{0\}$. For $K\in\K^n$ and a bounded set $L\subseteq\R^n$
with nonempty interior, denote by $N(K,L)$ the least number of translates
of $L$ covering $K$. A \emph{positive homothet} of $K$ is a set
$x+\gamma K$ with $x\in\R^n$ and $\gamma>0$. It is smaller if $\gamma<1$.
The \emph{covering number} $c(K)$ is the least number of translates
of $\operatorname{int}K$ covering $K$ or, equivalently, the least number
of smaller positive homothets covering $K$ (see~\cite[p.~1]{CHW}).
Taking the origin in $\operatorname{int}K$, we may increase all ratios
in a finite covering to their maximum. Thus
\begin{displaymath}
  c(K)=N(K,\operatorname{int}K)=\min_{0<\gamma<1}N(K,\gamma K).
\end{displaymath}

Hadwiger's covering conjecture~\cite{Hadwiger,GM} asserts that
$c(K)\leq 2^n$ for every $K\in\K^n$, with equality if and only if $K$
is a parallelotope, that is, a nonsingular affine image of a cube.
Levi~\cite{Levi} settled the planar case. In a preprint,
Aiger, Har-Peled, and \v Zu\v zi\'c~\cite[Theorem~1.1]{AHPZ} prove the
inequality for $n=3$. For the history of the conjecture and its relation
to illumination, see Martini and Soltan~\cite{MS} and Bezdek and Khan~\cite{BK}.

For each positive integer $m$ the \emph{covering functional} $\Gamma_m$
is defined by
\begin{displaymath}
  \Gamma_m(K)=\min\left\{\gamma>0\;\middle\vert\;N(K,\gamma K)\leq m\right\},
  \quad\forall K\in\K^n.
\end{displaymath}
Lassak~\cite{Lassak} studied $\Gamma_4(K)$ for planar convex bodies $K$.
Zong~\cite{Zong} used $\Gamma_m$ in his quantitative approach to Hadwiger's
conjecture. For bounds on $\Gamma_m$ see~\cite{HMW,WH}.

For every $K\in\K^n$ and every $\gamma>0$ we have
\begin{equation}\label{eq:volume}
  N(K,\gamma K)\geq\gamma^{-n}.
\end{equation}
By~\eqref{eq:volume} and $N(K,K)=1$, we have $1/2\leq\Gamma_{2^n}(K)\leq1$.
Every parallelotope attains the lower bound.

By compactness of the space of affine classes and continuity of
$\Gamma_m$ (see~\cite[pp.~2552--2553 and Theorem~A]{Zong}), the maximum
\begin{displaymath}
  \Gamma^+(n,m)=\max_{K\in\K^n}\Gamma_m(K)
\end{displaymath}
exists. The inequality in Hadwiger's conjecture in dimension $n$
is equivalent to $\Gamma^+(n,2^n)<1$.

Using $\Gamma(n,m)$ for $\Gamma^+(n,m)$, Zong~\cite[Remark~10]{Zong}
wrote, ``Nevertheless, it seems that $\lim_{n\to\infty}\Gamma(n,2^n)=1$.''
To prove this limit, it suffices to find $K_n\in\K^n$ such that
$\Gamma_{2^n}(K_n)\to1$.
Lian, Xia, Xue, and Zhang~\cite{LXXZ} obtained asymptotic upper bounds
strictly below one for $\Gamma_{2^n}$ on simplices and cross-polytopes.
Chen, He, and Wu~\cite[Theorems~1.1 and~1.5]{CHW}
proved that
\begin{displaymath}
  \lim_{n\to\infty} \Gamma_{2^n}(\Delta_n)=\frac12
  \quad\text{and}\quad
  \sup_{\substack{n\geq 2\\1\leq p\leq\infty}} \Gamma_{2^n}(B_p^n)<1,
\end{displaymath}
where $\Delta_n$ is an $n$-simplex and $B_p^n$ is the unit ball of $\ell_p^n$.
We obtain $\Gamma_{2^n}(K_n)\to1$ by taking hyperplane sections of cubes.

Let $\one=(1,\ldots,1)\in\R^{n+1}$ and $Q_{n+1}=[-1,1]^{n+1}$.
For $i\in[n+1]$ let $\pi_i\colon\R^{n+1}\to\R$ denote the projection
onto the $i$th coordinate. Put
\begin{equation}\label{eq:section}
  H=\one^\perp=\left\{x\in\R^{n+1}\;\middle\vert\;
    \sum_{i=1}^{n+1}\pi_i(x)=0\right\}
  \quad\text{and}\quad D_n=H\cap Q_{n+1}.
\end{equation}
For distances and diameters we use the maximum norm
$\|x\|_\infty=\max_{i\in[n+1]}|\pi_i(x)|$.
Orthogonality refers to the Euclidean inner product.
For each section we take interiors and translations in its affine hull,
identifying the hull with a vector space by choosing an origin in it.

\begin{theorem}\label{thm:limit}
For every $n\geq 1$ we have
\begin{displaymath}
  \Gamma^+(n,2^n)\geq \Gamma_{2^n}(D_n)\geq\frac{\sqrt{n+1}-2}{\sqrt{n+1}+2}.
\end{displaymath}
Consequently,
\begin{displaymath}
  \lim_{n\to\infty}\Gamma^+(n,2^n)=\lim_{n\to\infty}\Gamma_{2^n}(D_n)=1.
\end{displaymath}
\end{theorem}

Thus the limit is indeed $1$, as Zong suspected. Since $D_n$ is a centrally symmetric polytope, the supremum of $\Gamma_{2^n}$ over centrally symmetric $n$-polytopes also tends to one.

For fixed $\gamma\in(0,1)$, what is the least integer $m$ such that every $K\in\K^n$ can be covered by $m$ translates of $\gamma K$? Following Nasz\'odi~\cite[Definition~3.2]{Naszodi}, put
\begin{displaymath}
  h_n(\gamma)=\sup_{K\in\K^n}N(K,\gamma K)
  \quad\text{and}\quad h_n=\sup_{K\in\K^n}c(K).
\end{displaymath}
Restricting $K$ in the two suprema to centrally symmetric bodies gives
$h_n^{\mathrm{s}}(\gamma)$ and $h_n^{\mathrm{s}}$, respectively.
For $n\geq2$ and $0<\gamma<1$, the estimate of Bezdek and
Khan~\cite[Theorem~7.1]{BKindex} gives
\begin{displaymath}
  h_n(\gamma)\leq
  \left(\frac{\binom{2n}{n}^{1/n}-1+\gamma}{\gamma}\right)^n
  n(\ln n+\ln\ln n+5).
\end{displaymath}

Nasz\'odi~\cite[Theorem~1.2]{Naszodi} proved that for each $n$ there
exists $\gamma_n\in(0,1)$ with $h_n(\gamma_n)=h_n$. He asked
\cite[Question~3.3]{Naszodi} whether there exists $\gamma\in(0,1)$ such that
$h_n(\gamma)=h_n$ for every $n$.

\begin{theorem}\label{thm:product}
For each $\gamma\in(0,1)$ there exist $\delta_\gamma>0$ and a positive integer $n_\gamma$
such that, for every $n\geq n_\gamma$, there is a centrally symmetric polytope
$P\in\K^n$ satisfying
\begin{displaymath}
  N(P,\gamma P)\geq (2+\delta_\gamma)^n.
\end{displaymath}
Moreover, for every fixed $\gamma\in(0,1)$,
\begin{displaymath}
  \liminf_{n\to\infty}\left(\frac{h_n(\gamma)}{h_n}\right)^{1/n}>1
  \quad\text{and}\quad
  \liminf_{n\to\infty}\left(\frac{h_n^{\mathrm{s}}(\gamma)}{h_n^{\mathrm{s}}}\right)^{1/n}>1.
\end{displaymath}
\end{theorem}

For $0<\gamma<1/2$, the first assertion of Theorem~\ref{thm:product}
follows from~\eqref{eq:volume} with $\delta_\gamma=\gamma^{-1}-2$.
For every $\gamma\in(0,1)$ we use products of sections whose dimension
depends only on $\gamma$. By Theorem~\ref{thm:product}, $h_n(\gamma)>h_n$
for all sufficiently large $n$, answering
Nasz\'odi's question in the negative.

To estimate $1-\Gamma_{2^n}(D_n)$, we compare $N(D_n,\gamma D_n)$ with
\begin{displaymath}
  \#\left\{u\in\{-1,1\}^{n+1}\;\middle\vert\;
    \left|\sum_{i=1}^{n+1}\pi_i(u)\right|\leq(n+1)(1-\gamma)\right\}.
\end{displaymath}
Let $X$ be uniformly distributed on $\{-1,1\}^{n+1}$. The random
variables $X_i=\pi_i(X)$, $i\in[n+1]$, are independent and take the
values $1$ and $-1$ with equal probability. Their sum
$Z_{n+1}=\sum_{i=1}^{n+1}X_i$ has mean zero and variance $n+1$.

Let $\Phi$ be the standard normal distribution function. For a standard
normal random variable $Z$, put
\begin{displaymath}
  G(\xi)=\Pr(|Z|\leq \xi)=2\Phi(\xi)-1,\quad\forall \xi\geq 0.
\end{displaymath}

\begin{theorem}\label{thm:normal}
As $n\to\infty$, uniformly for $2\sqrt2-2\leq \gamma\leq 1$,
\begin{equation}\label{eq:normal}
  \frac{N(D_n,\gamma D_n)}{2^{n+1}}
    =G\bigl((1-\gamma)\sqrt{n+1}\bigr)+O(n^{-1/2}).
\end{equation}
In particular,
\begin{equation}\label{eq:median}
  \Gamma_{2^n}(D_n)=1-\frac{\Phi^{-1}(3/4)}{\sqrt n}+O(n^{-1}).
\end{equation}
\end{theorem}

\begin{corollary}\label{cor:quantile}
Fix $0<\delta<1/2$. As $n\to\infty$, uniformly over
the positive integers $m$ for which $\nu=m/2^{n+1}$ satisfies
$\delta\leq \nu\leq 1-\delta$, we have
\begin{displaymath}
  \Gamma_m(D_n)=1-\frac{\Phi^{-1}((1+\nu)/2)}{\sqrt{n+1}}+O_\delta(n^{-1}).
\end{displaymath}
\end{corollary}

In Section~\ref{sec:separation} we prove Theorem~\ref{thm:limit} by
projecting vertices of $Q_{n+1}$ onto $H$ and scaling the projections
about the origin. Cartesian products yield Theorem~\ref{thm:product}.
In Section~\ref{sec:bounds} we bound $N(D_n,\gamma D_n)$ by binomial sums
and determine $c(D_n)$ and $\Gamma_{c(D_n)}(D_n)$. In Section~\ref{sec:normal}
we apply the Berry--Esseen inequality to the sums and invert the bounds.

\section{Separated sets in cube sections}\label{sec:separation}

By~\eqref{eq:section}, $D_n$ is the closed unit ball of $H$ for the
maximum norm. Thus for $x$ and $y$ in $H$ and every $\gamma>0$ we have
\begin{equation}\label{eq:metric}
  x\in y+\gamma D_n\iff\|x-y\|_\infty\leq \gamma.
\end{equation}

For $x\in\R^{n+1}$ and $\sigma\in\{-1,1\}$ put
\begin{displaymath}
  I_\sigma(x)=\left\{i\in[n+1]\;\middle\vert\;\pi_i(x)=\sigma\right\}.
\end{displaymath}
For $k\in\overline{[n+1]}$ put
\begin{displaymath}
  L_{n+1,k}=\left\{u\in\{-1,1\}^{n+1}\;\middle\vert\;\#I_1(u)=k\right\}.
\end{displaymath}
For $u\in\{-1,1\}^{n+1}$ put $s(u)=\sum_{i=1}^{n+1}\pi_i(u)$.
Since $s(u)=2k-n-1$ for $u\in L_{n+1,k}$, we have the disjoint union
\begin{displaymath}
  V_{n+1}(\tau)=\left\{u\in\{-1,1\}^{n+1}\;\middle\vert\;|s(u)|\leq\tau\right\}
    =\bigcup_{\substack{k\in\overline{[n+1]}\\|2k-n-1|\leq\tau}}L_{n+1,k},
  \quad\forall \tau\geq0.
\end{displaymath}
Put $B_{n+1}(\tau)=\#V_{n+1}(\tau)$.
Since $\#L_{n+1,k}=\binom{n+1}{k}$, we have
\begin{equation}\label{eq:binomial}
  B_{n+1}(\tau)=\sum_{\substack{k\in\overline{[n+1]}\\|2k-n-1|\leq \tau}}\binom{n+1}{k}
        =2^{n+1}\Pr(|Z_{n+1}|\leq \tau).
\end{equation}
We call a nonnegative integer $t$ satisfying $t\equiv n+1\pmod 2$
an \emph{admissible index}. By~\eqref{eq:binomial}, $B_{n+1}(\tau)$ can
increase only when $\tau$ is an admissible index.
For each admissible $t$ with $2\leq t\leq n+1$ we have
\begin{displaymath}
  V_{n+1}(t)\setminus V_{n+1}(t-2)
    =L_{n+1,(n+1-t)/2}\cup L_{n+1,(n+1+t)/2},
\end{displaymath}
whence
\begin{displaymath}
  B_{n+1}(t)-B_{n+1}(t-2)=2\binom{n+1}{(n+1+t)/2}>0.
\end{displaymath}

Let $\Pi$ be the orthogonal projection onto $H$. For every vertex $u$
of $Q_{n+1}$ we have
\begin{equation}\label{eq:projection}
  \Pi(u)=u-\frac{s(u)}{n+1}\one
  \quad\text{and}\quad
  \|\Pi(u)-u\|_\infty=\frac{|s(u)|}{n+1}.
\end{equation}

\begin{lemma}\label{lem:separation}
For $0\leq\tau<n+1$ there exists $W\subseteq D_n$ with $\#W=B_{n+1}(\tau)$
such that, for all distinct $x$ and $y$ in $W$,
\begin{displaymath}
  \|x-y\|_\infty\geq 2\frac{n+1-\tau}{n+1+\tau}.
\end{displaymath}
\end{lemma}

\begin{proof}
For each $u\in V_{n+1}(\tau)$ put
\begin{displaymath}
  x_u=\frac{n+1}{n+1+\tau}\Pi(u).
\end{displaymath}
By~\eqref{eq:projection}, $\|\Pi(u)\|_\infty\leq 1+\tau/(n+1)$, so $x_u\in D_n$.
For distinct $u$ and $v$ in $V_{n+1}(\tau)$ we have
\begin{displaymath}
  \|u-v\|_\infty=2
  \quad\text{and}\quad
  \max\{\|\Pi(u)-u\|_\infty,\|\Pi(v)-v\|_\infty\}\leq\frac{\tau}{n+1}.
\end{displaymath}
Hence the triangle inequality gives
\begin{displaymath}
  \|x_u-x_v\|_\infty
    \geq\frac{n+1}{n+1+\tau}\left(2-\frac{2\tau}{n+1}\right)
    =2\frac{n+1-\tau}{n+1+\tau}>0.
\end{displaymath}
Thus
\begin{displaymath}
  W=\left\{x_u\;\middle\vert\;u\in V_{n+1}(\tau)\right\}\subseteq D_n
  \quad\text{and}\quad \#W=B_{n+1}(\tau).\qedhere
\end{displaymath}
\end{proof}

For Theorem~\ref{thm:limit} we need $\#W>2^n$.
Since $\E Z_{n+1}=0$ and $\Var(Z_{n+1})=n+1$, Chebyshev's inequality gives
$\Pr(|Z_{n+1}|>2\sqrt{n+1})\leq 1/4$. For $n\geq4$ put
\begin{displaymath}
  \theta_{n+1}=\frac{\sqrt{n+1}-2}{\sqrt{n+1}+2}.
\end{displaymath}
Then $2\sqrt{n+1}<n+1$, so we may apply Lemma~\ref{lem:separation}
with $\tau=2\sqrt{n+1}$. By~\eqref{eq:binomial} the resulting set
$W\subseteq D_n$ satisfies
\begin{equation}\label{eq:many}
  \#W\geq \tfrac34\,2^{n+1}
  \quad\text{and}\quad
  \min_{\substack{x,y\in W\\x\ne y}}\|x-y\|_\infty\geq 2\theta_{n+1}.
\end{equation}

\begin{proof}[Proof of Theorem~\ref{thm:limit}]
For $n\leq3$ we have $\sqrt{n+1}-2\leq0$.
Let $n\geq4$ and $0<\gamma<\theta_{n+1}$. For every $y\in H$ we have
$\operatorname{diam}_\infty(y+\gamma D_n)=2\gamma<2\theta_{n+1}$.
By~\eqref{eq:many}, $\#(W\cap(y+\gamma D_n))\leq1$, so
$N(D_n,\gamma D_n)\geq\#W>2^n$.
It follows that
\begin{displaymath}
  \theta_{n+1}\leq\Gamma_{2^n}(D_n)\leq\Gamma^+(n,2^n)\leq1.
\end{displaymath}
Both limits follow since $\theta_{n+1}\to1$.
\end{proof}

\begin{proof}[Proof of Theorem~\ref{thm:product}]
Fix $\gamma\in(0,1)$ and take $d=\lceil 16/(1-\gamma)^2\rceil$.
Then $\sqrt{d+1}>2(1+\gamma)/(1-\gamma)$, so $\theta_{d+1}>\gamma$.
By~\eqref{eq:many} in dimension $d$ we can choose $W\subseteq D_d$
with $\#W\geq(3/2)2^d$ and $\|x-y\|_\infty\geq2\theta_{d+1}$ for all distinct
$x$ and $y$ in $W$.
For $n\geq d$ write $n=kd+j$ with $j\in\overline{[d-1]}$ and put
\begin{displaymath}
  P=D_d^k\times[-1,1]^j
  \quad\text{and}\quad V=W^k\times\{-1,1\}^j,
\end{displaymath}
omitting the last factor if $j=0$. We identify the product of the
$k$ section hyperplanes and $\R^j$ with $\R^n$. Let $\|\cdot\|_P$ be
the maximum of the factor norms. Its unit ball is the centrally symmetric
polytope $P$. Let $x$ and $y$ be distinct points of $V$. If $x$ and $y$
differ in one of the first $k$ factors, then $\|x-y\|_P\geq2\theta_{d+1}>2\gamma$.
Otherwise $j>0$ and $\|x-y\|_P=2>2\gamma$. Since
$\operatorname{diam}_P(z+\gamma P)=2\gamma$, we have
$\#(V\cap(z+\gamma P))\leq1$ for every $z\in\R^n$. Consequently,
\begin{equation}\label{eq:gain}
  N(P,\gamma P)\geq\#V=(\#W)^k2^j
    \geq 2^n(3/2)^{\lfloor n/d\rfloor}.
\end{equation}
Since $\lfloor n/d\rfloor\geq n/(2d)$ for $n\geq d$, we may take
\begin{displaymath}
  n_\gamma=d
  \quad\text{and}\quad \delta_\gamma=2\bigl((3/2)^{1/(2d)}-1\bigr).
\end{displaymath}

For every $x\in\R^n$ and $0<\eta<1$ we have
$\#(\{-1,1\}^n\cap(x+\eta[-1,1]^n))\leq1$. Thus
$2^n\leq h_n^{\mathrm{s}}\leq h_n$. By Gorodzha's
estimate~\cite[Theorem~2]{Gorodzha},
\begin{displaymath}
  h_n\leq 2^n(n\ln n+n\ln\ln n+O(n)).
\end{displaymath}
Consequently $h_n^{1/n}\to2$. For centrally symmetric bodies the estimate
of Rogers and Zong~\cite{RZ} suffices. More explicitly, since
$c(K)=\lim_{\eta\uparrow1}N(K,\eta K)$, Artstein-Avidan and
Slomka~\cite[Corollary~1.11]{AS} give
\begin{displaymath}
  h_n^{\mathrm{s}}\leq 2^n(n\ln n+n\ln\ln n+5n),\quad\forall n\geq3.
\end{displaymath}
For $n=2$ the estimate follows from $h_2^{\mathrm{s}}\leq4$
(see~\cite[pp.~369--370]{Levi}). Thus
$(h_n^{\mathrm{s}})^{1/n}\to2$ independently of Gorodzha's estimate.

As $P$ is centrally symmetric, \eqref{eq:gain} yields
\begin{displaymath}
  h_n(\gamma)\geq h_n^{\mathrm{s}}(\gamma)\geq 2^n(3/2)^{\lfloor n/d\rfloor}.
\end{displaymath}
Since $\lfloor n/d\rfloor/n\to 1/d$, both limit inferiors in
Theorem~\ref{thm:product} are at least $(3/2)^{1/d}>1$.
\end{proof}

\begin{corollary}\label{cor:subexp}
Let $m_n$ be positive integers with $\log_2 m_n=n+o(n)$.
Then
\begin{displaymath}
  \lim_{n\to\infty}\left(\sup_P\Gamma_{m_n}(P)\right)=1,
\end{displaymath}
where the supremum is over all centrally symmetric polytopes in $\K^n$.
In particular, the limit holds for $m_n=2^n$ and for $m_n=h_n$.
\end{corollary}

\begin{proof}
Fix $\gamma\in(0,1)$. Since $m_n^{1/n}\to 2$, Theorem~\ref{thm:product}
gives, for all sufficiently large $n$, a centrally symmetric $n$-polytope
$P$ with $N(P,\gamma P)\geq(2+\delta_\gamma)^n>m_n$. Hence
\begin{displaymath}
  \gamma<\Gamma_{m_n}(P)\leq\sup_P\Gamma_{m_n}(P)\leq1.
\end{displaymath}
Letting $\gamma$ tend to one proves the assertion. In particular,
$h_n^{1/n}\to2$ gives the case $m_n=h_n$.
\end{proof}

\section{Covering bounds from the sets \texorpdfstring{$V_{n+1}(t)$}{V\_(n+1)(t)}}\label{sec:bounds}

In the proof of Lemma~\ref{lem:separation} we used one point $x_u\in D_n$
for each $u\in V_{n+1}(\tau)$. To prove~\eqref{eq:lower} we associate
with each $u\in V_{n+1}(t)$ a finite set $A_u\subseteq D_n$
such that for every $i\in[n+1]$ some $x\in A_u$ satisfies $\pi_i(x)=\pi_i(u)$.

\begin{proposition}\label{prop:bounds}
Let $n\geq 2$ and let $t$ be admissible. Put
\begin{displaymath}
  \rho_t=\frac{t}{n+t-1}
  \quad\text{and}\quad
  \eps_t=\frac{t(n-t+3)}{(n+1)(n+1+t)}.
\end{displaymath}
If $t\in\overline{[n-1]}$ and $0<\gamma<1-\rho_t$, then
\begin{equation}\label{eq:lower}
  N(D_n,\gamma D_n)\geq B_{n+1}(t).
\end{equation}
If $2\leq t\leq n+1$ and $\gamma\geq 1-\eps_t$, then
\begin{equation}\label{eq:upper}
  N(D_n,\gamma D_n)\leq B_{n+1}(t-2).
\end{equation}
\end{proposition}

For $0<\alpha<n+1$ put
\begin{displaymath}
  P_{n+1,\alpha}=\left\{x\in[0,1]^{n+1}\;\middle\vert\;
    \sum_{i=1}^{n+1}\pi_i(x)=\alpha\right\}.
\end{displaymath}
For $S\subseteq[n+1]$ let $\one_S$ denote the indicator vector of $S$.

\begin{proof}[Proof of~\eqref{eq:lower}]
Fix integers $a$ and $b$ with $1\leq a\leq b\leq n$. To include the
noncentral section in Example~\ref{ex:exact}, we first prove a bound
for parallel sections of $[0,1]^{n+1}$. Put
\begin{displaymath}
  \rho=\frac{b-a}{n+b-a-1}
  \quad\text{and}\quad \alpha=a+\rho(n-a)=b-\rho(b-1).
\end{displaymath}
Since $0\leq b-a\leq n-1$, we have $0\leq\rho\leq1/2$ and $a\leq \alpha\leq b$.
We shall prove that
\begin{equation}\label{eq:parallel}
  N(P_{n+1,\alpha},\gamma P_{n+1,\alpha})\geq\sum_{k=a}^b\binom{n+1}{k},
  \quad\forall \gamma\in(0,1-\rho).
\end{equation}
Since $o=\frac{\alpha}{n+1}\one\in(0,1)^{n+1}$,
$P_{n+1,\alpha}$ has affine hull $o+H$ and dimension $n$.
Fix $0<\gamma<1-\rho$ and let $T$ be a translate of $\gamma P_{n+1,\alpha}$
in $o+H$. Then $T=o+z+\gamma(P_{n+1,\alpha}-o)$ for some $z\in H$,
so $|\pi_i(x)-\pi_i(y)|\leq\gamma$ for all $x$ and $y$ in $T$ and all $i\in[n+1]$.

Put
\begin{displaymath}
  \mathcal S=\left\{S\subseteq[n+1]\;\middle\vert\;a\leq\#S\leq b\right\}.
\end{displaymath}
For $S\in\mathcal S$ put $k=\#S$. If $k=\alpha$, put $F_S=\{\one_S\}$.
If $k<\alpha$, put
\begin{displaymath}
  F_S=\left\{\one_S+\frac{\alpha-k}{n-k}\one_{[n+1]\setminus(S\cup\{i\})}
    \;\middle\vert\;i\in[n+1]\setminus S\right\}.
\end{displaymath}
Since $k<\alpha\leq n$, we have
\begin{displaymath}
  0<\frac{\alpha-k}{n-k}=\rho-\frac{(1-\rho)(k-a)}{n-k}\leq\rho.
\end{displaymath}
If $k>\alpha$, put
\begin{displaymath}
  F_S=\left\{\one_S-\frac{k-\alpha}{k-1}\one_{S\setminus\{i\}}
    \;\middle\vert\;i\in S\right\}.
\end{displaymath}
Since $k>\alpha\geq1$, we have
\begin{displaymath}
  0<\frac{k-\alpha}{k-1}=\rho-\frac{(1-\rho)(b-k)}{k-1}\leq\rho.
\end{displaymath}
In all three cases $\sum_{i=1}^{n+1}\pi_i(x)=\alpha$ for every $x\in F_S$.

Thus $\emptyset\ne F_S\subseteq P_{n+1,\alpha}$, and for each $i\in[n+1]$ we have
\begin{equation}\label{eq:facets}
  \max_{x\in F_S}\|x-\one_S\|_\infty\leq\rho
  \quad\text{and}\quad
  F_S\cap\left\{x\in\R^{n+1}\;\middle\vert\;\pi_i(x)=\pi_i(\one_S)\right\}\ne\emptyset.
\end{equation}
The choice of a point of $F_S$ in the second part of~\eqref{eq:facets}
may depend on $i$.

\smallskip
\noindent
\emph{(i) $\#\left\{S\in\mathcal S\;\middle\vert\;T\cap F_S\ne\emptyset\right\}\leq2$.}
Consider the classes
\begin{displaymath}
  \left\{S\in\mathcal S\;\middle\vert\;\#S\leq\alpha\right\}
  \quad\text{and}\quad
  \left\{S\in\mathcal S\;\middle\vert\;\#S>\alpha\right\}.
\end{displaymath}
For distinct $S$ and $S'$ in one class, interchanging them if necessary,
choose $i\in S\setminus S'$. Let $x\in F_S$ and $y\in F_{S'}$.
If $\#S\leq\alpha$, then $\pi_i(x)=1$ and $\pi_i(y)\leq\rho$.
If $\#S>\alpha$, then $\pi_i(x)\geq1-\rho$ and $\pi_i(y)=0$.
In either case $\pi_i(x)-\pi_i(y)\geq 1-\rho>\gamma$,
so $T$ cannot meet both $F_S$ and $F_{S'}$.

\smallskip
\noindent
\emph{(ii) If $F_S\subseteq T$, then $T\cap F_{S'}=\emptyset$ for
every $S'\in\mathcal S\setminus\{S\}$.}
Fix $S'\in\mathcal S\setminus\{S\}$ and choose
$i\in[n+1]$ for which $\pi_i(\one_S)\ne\pi_i(\one_{S'})$. By~\eqref{eq:facets},
there exists $x\in F_S$ with $\pi_i(x)=\pi_i(\one_S)$. For every $y\in F_{S'}$ we have
$|\pi_i(x)-\pi_i(y)|\geq1-\rho>\gamma$. Since $x\in T$, no such $y$ lies in $T$.

\smallskip
Let $T_1,\ldots,T_m$ be translates of $\gamma P_{n+1,\alpha}$ covering
$P_{n+1,\alpha}$. Put
\begin{displaymath}
  I=\left\{(S,j)\in\mathcal S\times[m]\;\middle\vert\;
      F_S\cap T_j\ne\emptyset\right\}
  \quad\text{and}\quad
  J_S=\left\{j\in[m]\;\middle\vert\;(S,j)\in I\right\},\quad S\in\mathcal S.
\end{displaymath}
Since $F_S$ is nonempty and covered, $J_S\ne\emptyset$. If $J_S=\{j\}$,
then $F_S\subseteq T_j$, so by~(ii) no other pair in $I$ has second
component $j$. Put
\begin{displaymath}
  m_1=\#\left\{S\in\mathcal S\;\middle\vert\;\#J_S=1\right\}.
\end{displaymath}
Counting the pairs $(S,j)\in I$ with $\#J_S\geq2$ first by $S$ and
then by $j$, we obtain from~(i)
\begin{displaymath}
  2(\#\mathcal S-m_1)\leq\#I-m_1\leq2(m-m_1)
  \quad\text{and hence}\quad m\geq\#\mathcal S=\sum_{k=a}^b\binom{n+1}{k},
\end{displaymath}
proving~\eqref{eq:parallel}.

For admissible $t\in\overline{[n-1]}$ take $a=(n+1-t)/2$ and $b=(n+1+t)/2$.
Then $1\leq a\leq b\leq n$, $b-a=t$, and $n-a=b-1$.
Adding $\alpha=a+\rho(n-a)$ and $\alpha=b-\rho(b-1)$ gives
$2\alpha=a+b=n+1$. Also $\rho=\rho_t$.
By~\eqref{eq:binomial} the sum in~\eqref{eq:parallel} equals $B_{n+1}(t)$.
The affine map $x\mapsto 2x-\one$ takes $P_{n+1,(n+1)/2}$ onto $D_n$,
proving~\eqref{eq:lower}. For $u=2\one_S-\one$ the associated set is
$A_u=\left\{2x-\one\;\middle\vert\;x\in F_S\right\}$.
\end{proof}

\begin{proof}[Proof of~\eqref{eq:upper}]
Fix an admissible $t$ with $2\leq t\leq n+1$.
We first cover $D_n$ by cubes and then project their centres onto $H$.
Put
\begin{displaymath}
  b=\frac{n+1+t}2,\qquad \eta=\frac{n+1-b}b=\frac{n+1-t}{n+1+t},
  \quad\text{and}\quad \omega=\frac{1-\eta}2=\frac{t}{n+1+t}.
\end{displaymath}
Since $2(b-1)=n+1+t-2$, we have
\begin{displaymath}
  V_{n+1}(t-2)=\left\{u\in\{-1,1\}^{n+1}\;\middle\vert\;
    \max_{\sigma\in\{-1,1\}}\#I_\sigma(u)\leq b-1\right\}.
\end{displaymath}
For each $u\in V_{n+1}(t-2)$ consider the cube
\begin{displaymath}
  R_u=\omega u+(1-\omega)Q_{n+1}
  =\left\{x\in\R^{n+1}\;\middle\vert\;
      -\eta\leq\pi_i(u) \pi_i(x)\leq 1\text{ for every }i\in[n+1]\right\}.
\end{displaymath}
Indeed, $\omega+(1-\omega)[-1,1]=[2\omega-1,1]=[-\eta,1]$.

Fix $x\in D_n$. For $\sigma\in\{-1,1\}$ put
\begin{displaymath}
  J_\sigma=\left\{i\in[n+1]\;\middle\vert\;\sigma\pi_i(x)>\eta\right\}.
\end{displaymath}
If $\#J_\sigma\geq b$, then
\begin{displaymath}
  0=\sum_{i=1}^{n+1}\sigma\pi_i(x)>b\eta-(n+1-b)=0.
\end{displaymath}
Thus $\#J_\sigma\leq b-1$. Set $\pi_i(u)=\sigma$ for $i\in J_\sigma$.
For $i\in[n+1]\setminus(J_1\cup J_{-1})$ we have $|\pi_i(x)|\leq\eta$,
so $-\eta\leq\pi_i(u)\pi_i(x)\leq1$ for either choice of $\pi_i(u)$.
Choose the remaining coordinates of $u$ one at a time. If $r_\sigma$ denotes
the number of coordinates already assigned the value $\sigma$, then before
each choice $r_1+r_{-1}\leq n<2(b-1)$. We can therefore choose
$\pi_i(u)=\sigma$ with $r_\sigma<b-1$. Thus $u\in V_{n+1}(t-2)$
and $x\in R_u$. Hence $D_n\subseteq\bigcup_{u\in V_{n+1}(t-2)}R_u$.

Projecting the centre $\omega u$ of $R_u$ onto $H$ gives $y_u=\omega\Pi(u)$.
By~\eqref{eq:projection}, for $x\in R_u\cap H$ we have
\begin{displaymath}
  \begin{aligned}
    \|x-y_u\|_\infty
      &\leq\|x-\omega u\|_\infty+\|\omega u-y_u\|_\infty\\
      &\leq 1-\omega+\omega\frac{|s(u)|}{n+1}
       \leq 1-\omega+\omega\frac{t-2}{n+1}\\
      &=1-\frac{t(n-t+3)}{(n+1)(n+1+t)}=1-\eps_t.
  \end{aligned}
\end{displaymath}
By~\eqref{eq:metric}, for every $\gamma\geq1-\eps_t$ we have
\begin{displaymath}
  D_n\subseteq\bigcup_{u\in V_{n+1}(t-2)}(y_u+\gamma D_n).\qedhere
\end{displaymath}
\end{proof}

For an admissible $t$ with $2\leq t\leq n-1$ and a positive integer $m$,
Proposition~\ref{prop:bounds} gives
\begin{equation}\label{eq:inverse}
  B_{n+1}(t-2)\leq m<B_{n+1}(t)\implies
  \eps_t\leq 1-\Gamma_m(D_n)\leq\rho_t.
\end{equation}
Indeed, for $0<\gamma<1-\rho_t$, \eqref{eq:lower} gives
$N(D_n,\gamma D_n)\geq B_{n+1}(t)>m$, whereas \eqref{eq:upper} gives
$N(D_n,(1-\eps_t)D_n)\leq B_{n+1}(t-2)\leq m$.
The interval $[\eps_t,\rho_t]$ for $1-\Gamma_m(D_n)$ in~\eqref{eq:inverse}
has length
\begin{displaymath}
  \rho_t-\eps_t
    =\frac{t\bigl((n+1)t+(t-2)^2\bigr)}{(n+1)(n+1+t)(n+t-1)}.
\end{displaymath}
For fixed $\beta>0$ we have $\rho_t-\eps_t=O_\beta(n^{-1})$ uniformly
for admissible $t$ in~\eqref{eq:inverse} with $t\leq \beta\sqrt{n+1}$.

\begin{example}\label{ex:exact}
Let $n\geq 2$ and let $t\in\overline{[n-1]}$ be admissible. If $\eps_{t+2}>\rho_t$,
then~\eqref{eq:lower} at $t$ and~\eqref{eq:upper} at $t+2$ give
\begin{displaymath}
  N(D_n,\gamma D_n)=B_{n+1}(t),
  \quad\forall \gamma\in[1-\eps_{t+2},1-\rho_t).
\end{displaymath}
For odd $n\geq 3$, take $t=0$. Then
\begin{displaymath}
  N(D_n,\gamma D_n)=\binom{n+1}{(n+1)/2},
  \quad\forall \gamma\in[(n+1)/(n+3),1).
\end{displaymath}
For $t=1$ the cases $n=4$ and $n=6$ give
\begin{displaymath}
  N(D_4,\gamma D_4)=20,\quad\forall \gamma\in[7/10,3/4)
  \quad\text{and}\quad
  N(D_6,\gamma D_6)=70,\quad\forall \gamma\in[26/35,5/6).
\end{displaymath}
For $n=5$, taking $a=3$ and $b=4$ in~\eqref{eq:parallel} gives
$\alpha=17/5$ and $\rho=1/5$. Thus for the noncentral section
$P_{6,17/5}$ and $0<\gamma<4/5$ we have
\begin{displaymath}
  N(P_{6,17/5},\gamma P_{6,17/5})\geq\binom63+\binom64=35.
\end{displaymath}
By~\eqref{eq:lower} with $t=1$, the lower bounds $20$ and $70$
hold for all $0<\gamma<3/4$ and $0<\gamma<5/6$, respectively.
Since $20>2^4$, $35>2^5$, and $70>2^6$, we obtain
\begin{displaymath}
  \Gamma_{2^4}(D_4)\geq\frac34,\qquad \Gamma_{2^5}(P_{6,17/5})\geq\frac45,
  \quad\text{and}\quad \Gamma_{2^6}(D_6)\geq\frac56.
\end{displaymath}
\end{example}

For admissible $t\in\overline{[n-1]}$, the condition $\eps_{t+2}>\rho_t$ in
Example~\ref{ex:exact} is equivalent to
\begin{displaymath}
  (n+1)\bigl(2(n+1)-(t+2)^2\bigr)>t(t^2-4).
\end{displaymath}
Fix $0<\beta<\sqrt2$. For $0\leq t\leq\beta\sqrt{n+1}$ we have, with a
constant $\chi_\beta$ depending only on $\beta$,
\begin{displaymath}
  (n+1)\bigl(2(n+1)-(t+2)^2\bigr)-t(t^2-4)
  \geq (2-\beta^2)(n+1)^2-\chi_\beta n^{3/2}.
\end{displaymath}
Hence for all sufficiently large $n$ the interval
$[1-\eps_{t+2},1-\rho_t)$ is nonempty for every admissible
$t\leq\beta\sqrt{n+1}$.

Put $\zeta=G^{-1}(1/2)=\Phi^{-1}(3/4)$.
Since $2\Pr(|Z|>\sqrt2)<\E Z^2=1$, we have $G(\sqrt2)>1/2$.
Choose $\beta\in(\zeta,\sqrt2)$ and let $t_n$ be admissible indices
such that $t_n/\sqrt{n+1}\to\zeta$.
For all sufficiently large $n$ we have $t_n\leq\beta\sqrt{n+1}$.
Thus $[1-\eps_{t_n+2},1-\rho_{t_n})$ is nonempty, and for every
$\gamma$ in this interval Example~\ref{ex:exact} and~\eqref{eq:berry} give
\begin{displaymath}
  2^{-n-1}N(D_n,\gamma D_n)=2^{-n-1}B_{n+1}(t_n)\to G(\zeta)=1/2.
\end{displaymath}

For odd $n\geq3$ the left endpoint $(n+1)/(n+3)$ in the case $t=0$
of Example~\ref{ex:exact} cannot be decreased. In fact, we can determine
both $c(D_n)$ and $\Gamma_{c(D_n)}(D_n)$ for every $n\geq1$.

\begin{proposition}\label{prop:min}
For $n\geq1$ put $k=\lfloor(n+1)/2\rfloor$ and $m=\binom{n+1}{k}$. Then
\begin{displaymath}
  c(D_n)=m\quad\text{and}\quad\Gamma_m(D_n)=\frac{n+1}{2(k+1)}.
\end{displaymath}
\end{proposition}

\begin{proof}
Put $\gamma_*=(n+1)/(2(k+1))$, $\beta=1-\gamma_*$, and $\alpha=(n+1-k)\beta/k$.
For $S\subseteq[n+1]$ with $\#S=k$ put
\begin{displaymath}
  y_S=\alpha\one_S-\beta\one_{[n+1]\setminus S}.
\end{displaymath}
Since $k\alpha=(n+1-k)\beta$, we have $y_S\in H$.
If $n=2k-1$, then $\alpha=\beta=1/(k+1)$. If $n=2k$, then
$\beta=1/(2(k+1))$ and $\alpha=1/(2k)$. In both cases
$\beta\leq \alpha\leq 1/(k+1)$ and $k/(k+1)\leq \gamma_*<1$.

Given $x\in D_n$, choose $S$ to index the $k$ largest coordinates of
$x$, breaking ties arbitrarily. After relabelling, we may assume that
$\pi_1(x)\geq\cdots\geq\pi_{n+1}(x)$ and $S=[k]$. Then
\begin{displaymath}
  (k+1)\pi_{k+1}(x)-(n-k)\leq\sum_{i=1}^{n+1}\pi_i(x)=0
    \leq k-1+(n-k+2)\pi_k(x).
\end{displaymath}
Since $n-k+2\geq k+1$, we obtain
\begin{displaymath}
  \pi_k(x)\geq-\frac{k-1}{n-k+2}\geq-\frac{k-1}{k+1}
  \quad\text{and}\quad \pi_{k+1}(x)\leq\frac{n-k}{k+1}=2\gamma_*-1.
\end{displaymath}
For $i\in[k]$ it follows that
\begin{displaymath}
  \alpha-\pi_i(x)\leq\frac{k}{k+1}\leq\gamma_*
  \quad\text{and}\quad
  \pi_i(x)-\alpha\leq1-\alpha\leq\gamma_*.
\end{displaymath}
For $i\in[n+1]\setminus[k]$ we have
$-\gamma_*\leq \pi_i(x)+\beta\leq \gamma_*$.
Hence $x\in y_S+\gamma_* D_n$ by~\eqref{eq:metric}.

For the lower bounds on $c(D_n)$ and $\Gamma_m(D_n)$ put
\begin{displaymath}
  W=\left\{w\in\{-1,0,1\}^{n+1}\;\middle\vert\;
    \#I_1(w)=\#I_{-1}(w)=k\right\}\subseteq D_n.
\end{displaymath}
Let $T$ be a translate of $\gamma D_n$ with $0<\gamma<1$.
For all $x$ and $y$ in $T$ and each $i\in[n+1]$ we have
\begin{displaymath}
  |\pi_i(x)-\pi_i(y)|\leq\|x-y\|_\infty\leq2\gamma<2.
\end{displaymath}
Thus we can choose $u\in\{-1,1\}^{n+1}$ such that, for each $i\in[n+1]$,
\begin{displaymath}
  \pi_i(w)=\pi_i(u)\quad\text{whenever }w\in T\cap W\text{ and }\pi_i(w)\ne0.
\end{displaymath}

If $n=2k-1$, then $W=L_{n+1,k}$ and $\#W=m$.
Since $T\cap W\subseteq\{u\}$, we have $\#(T\cap W)\leq1$.

Now let $n=2k$. Choosing the $k$ positive coordinates and then the
position of the zero gives $\#W=(k+1)m$.
Suppose that $T\cap W\ne\emptyset$. Then $\#I_1(u)\geq k$ and $\#I_{-1}(u)\geq k$.
Since $\#I_1(u)+\#I_{-1}(u)=2k+1$, we have $\#I_\sigma(u)=k+1$
for one $\sigma\in\{-1,1\}$. Hence
\begin{displaymath}
  T\cap W\subseteq\left\{u-\sigma\one_{\{i\}}\;\middle\vert\;i\in I_\sigma(u)\right\}.
\end{displaymath}
Consequently $\#(T\cap W)\leq k+1$.

In either case $\#(T\cap W)\leq\#W/m$, so $N(D_n,\gamma D_n)\geq m$
for $0<\gamma<1$. Since $\gamma_*<1$, we obtain
\begin{displaymath}
  m\leq c(D_n)\leq N(D_n,\gamma_*D_n)\leq m.
\end{displaymath}

It remains to show that $\Gamma_m(D_n)\geq\gamma_*$. Suppose, to the
contrary, that $T_1,\ldots,T_m$ are translates of
$\gamma D_n$ covering $D_n$ for some $0<\gamma<\gamma_*$. By the bounds
on $\#(T_j\cap W)$ just proved,
\begin{displaymath}
  \#W\leq\sum_{j=1}^m\#(T_j\cap W)
    \leq m\cdot\frac{\#W}{m}=\#W.
\end{displaymath}
Thus $\#(T_j\cap W)=\#W/m$ for every $j\in[m]$.
Fix $j\in[m]$ and denote the sign vector chosen for $T_j$ by $u_j$.
If $n=2k-1$, then $T_j\cap W=\{u_j\}$. If $n=2k$, then
$\#(T_j\cap W)=k+1$, so for the sign $\sigma$ with $\#I_\sigma(u_j)=k+1$,
\begin{displaymath}
  T_j\cap W=\left\{u_j-\sigma\one_{\{i\}}\;\middle\vert\;i\in I_\sigma(u_j)\right\}.
\end{displaymath}
In either case, for each $i\in[n+1]$ there exists $w\in T_j\cap W$
with $\pi_i(w)=\pi_i(u_j)$. Thus $u_j$ is unique.

For each $U\subseteq[n+1]$ with $\#U=k+1$ put
$x_U=2\gamma_*\one_U-\one$. Since $0<\gamma_*<1$ and
$2\gamma_*(k+1)=n+1$, we have $x_U\in D_n$. We claim that for each
$\delta\in\{-1,1\}$,
\begin{displaymath}
  \delta x_U\in T_j\implies
  u_j=\delta(2\one_U-\one).
\end{displaymath}
Indeed, suppose that $\delta x_U\in T_j$ and that
$\pi_i(u_j)\ne\delta\pi_i(2\one_U-\one)$ for some $i\in[n+1]$.
Choose $w\in T_j\cap W$ with $\pi_i(w)=\pi_i(u_j)$. Then
\begin{displaymath}
  2\gamma\geq\|\delta x_U-w\|_\infty\geq|\delta\pi_i(x_U)-\pi_i(w)|
  =\begin{cases}
    2\gamma_* & \text{if }i\in U,\\
    2 & \text{if }i\notin U,
  \end{cases}
\end{displaymath}
contrary to $\gamma<\gamma_*<1$.

For $n=2k-1$ we have $u_j\in L_{n+1,k}$ for every $j\in[m]$ and
$2\one_U-\one\in L_{n+1,k+1}$, so no $T_j$ can contain $x_U$.
For $n=2k$ we have
\begin{displaymath}
  V_{n+1}(1)=\left\{\pm(2\one_U-\one)\;\middle\vert\;
    U\subseteq[n+1],\ \#U=k+1\right\}\subseteq\{u_1,\ldots,u_m\},
\end{displaymath}
although
\begin{displaymath}
  B_{n+1}(1)=\binom{n+1}{k+1}+\binom{n+1}{k}=2m.
\end{displaymath}
In either case we obtain a contradiction. Thus $\Gamma_m(D_n)=\gamma_*$.
\end{proof}

By Proposition~\ref{prop:min} and Stirling's formula,
\begin{displaymath}
  \frac{c(D_n)}{2^n}\sim 2\sqrt{\frac{2}{\pi(n+1)}}\longrightarrow 0,
\end{displaymath}
whereas $\Gamma_{2^n}(D_n)\to1$ by Theorem~\ref{thm:limit}. For $m=c(D_n)$ the proportion
$m/2^{n+1}$ tends to zero, so Corollary~\ref{cor:quantile} does not
give the value of $\Gamma_m(D_n)$ in Proposition~\ref{prop:min}.

\section{Normal approximation and quantiles}\label{sec:normal}

For~\eqref{eq:normal} we choose the least admissible $t$ with
$B_{n+1}(t)\geq N(D_n,\gamma D_n)$. For~\eqref{eq:inverse} we choose
the least admissible $t$ with $B_{n+1}(t)>m$.

By symmetry of $Z_{n+1}$ and~\eqref{eq:binomial}, for every real $\tau\geq 0$,
\begin{equation}\label{eq:symmetry}
  2^{-n-1}B_{n+1}(\tau)=1-2\Pr(Z_{n+1}>\tau)=2\Pr(Z_{n+1}\leq \tau)-1.
\end{equation}
Write $\varphi(\xi)=\Phi'(\xi)=(2\pi)^{-1/2}\exp(-\xi^2/2)$.
The independent variables $Y_i=X_i/\sqrt{n+1}$ have mean zero and satisfy
\begin{displaymath}
  \sum_{i=1}^{n+1}\Var(Y_i)=1
  \quad\text{and}\quad
  \sum_{i=1}^{n+1}\E|Y_i|^3=(n+1)^{-1/2}.
\end{displaymath}
Hence~\eqref{eq:symmetry} and the Berry--Esseen inequality
\cite[Theorem~0.1]{Vershynin} at $\tau/\sqrt{n+1}$ give, for an
absolute constant $\chi$,
\begin{equation}\label{eq:berry}
  \left|2^{-n-1}B_{n+1}(\tau)-G(\tau/\sqrt{n+1})\right|\leq\frac{2\chi}{\sqrt{n+1}},
  \quad\forall \tau\geq 0.
\end{equation}
Put $\chi_1=2\chi+4\varphi(0)$.
Let $t$ be admissible with $2\leq t\leq n+1$. For every real
$\omega$ satisfying $B_{n+1}(t-2)\leq\omega\leq B_{n+1}(t)$ we have
\begin{equation}\label{eq:between}
  \left|2^{-n-1}\omega-G(t/\sqrt{n+1})\right|
    \leq\frac{\chi_1}{\sqrt{n+1}}.
\end{equation}
Indeed, apply~\eqref{eq:berry} at $t-2$ and $t$. Since
$0\leq G'\leq2\varphi(0)$ on $[0,\infty)$, we have
\begin{displaymath}
  0\leq G\left(\frac{t}{\sqrt{n+1}}\right)-G\left(\frac{t-2}{\sqrt{n+1}}\right)
    \leq\frac{4\varphi(0)}{\sqrt{n+1}}.
\end{displaymath}

\begin{proof}[Proof of~\eqref{eq:normal} in Theorem~\ref{thm:normal}]
Fix $n\geq7$ and $\gamma\in[2\sqrt2-2,1]$. Put
$m_0=N(D_n,\gamma D_n)$ and $\kappa=(1-\gamma)\sqrt{n+1}$.
We need an admissible $t$ such that $B_{n+1}(t)\geq m_0$ and
$t+2\leq n-1$, so that~\eqref{eq:lower} applies at $t+2$.

Put
\begin{displaymath}
  \alpha=\sqrt2-1
  \quad\text{and}\quad
  j=\min\left\{i\;\middle\vert\;i\text{ is admissible and }i\geq\alpha(n+1)\right\}.
\end{displaymath}
Since $n\geq7$,
$2<\alpha(n+1)\leq j<\alpha(n+1)+2\leq n-1$.
The inequalities $j-2<\alpha(n+1)$ and $j\geq\alpha(n+1)$ give
\begin{displaymath}
  \eps_j=\frac{n-j+3}{n+1}\frac{j}{n+1+j}
    \geq (1-\alpha)\frac{\alpha}{1+\alpha}=3-2\sqrt2\geq 1-\gamma.
\end{displaymath}
It follows from~\eqref{eq:upper} that $m_0\leq B_{n+1}(j-2)$.
Put
\begin{displaymath}
  t=\min\left\{i\;\middle\vert\;i\text{ is admissible and }B_{n+1}(i)\geq m_0\right\}.
\end{displaymath}
Then $t\leq j-2<\alpha(n+1)$.
Put $\xi=t/\sqrt{n+1}$. Since
$t+2\leq j\leq n-1$, we have $m_0\leq B_{n+1}(t)<B_{n+1}(t+2)$.
If $\gamma<1-\rho_{t+2}$, then~\eqref{eq:lower} would give
$m_0\geq B_{n+1}(t+2)$. Consequently
\begin{displaymath}
  \kappa\leq\sqrt{n+1}\,\rho_{t+2}=\frac{(t+2)\sqrt{n+1}}{n+1+t}
    \leq \xi+\frac2{\sqrt{n+1}}.
\end{displaymath}
If $t\leq1$, then $2^{-n-1}m_0\leq2^{-n-1}B_{n+1}(1)=O(n^{-1/2})$
by~\eqref{eq:berry}. Also $0\leq\kappa\leq3/\sqrt{n+1}$, so
$G(\kappa)=O(n^{-1/2})$. When $\gamma=1$, we have $m_0=1$ and $t\leq1$.

Suppose that $t\geq2$. Minimality of $t$ gives
$B_{n+1}(t-2)<m_0\leq B_{n+1}(t)$. By~\eqref{eq:between} with $\omega=m_0$,
$2^{-n-1}m_0=G(\xi)+O(n^{-1/2})$. If $\gamma\geq1-\eps_t$, then
\eqref{eq:upper} would give $m_0\leq B_{n+1}(t-2)$. Thus $1-\gamma>\eps_t$.
Using $t<\alpha(n+1)$ and $(1-\alpha)/(1+\alpha)=\alpha$, we obtain
\begin{displaymath}
  \kappa>\sqrt{n+1}\,\eps_t\geq \xi\frac{n+1-t}{n+1+t}\geq\alpha \xi
  \quad\text{and}\quad
  \xi-\kappa\leq\frac{2t\xi}{n+1+t}\leq\frac{2\xi^2}{\sqrt{n+1}}.
\end{displaymath}
Hence $|\kappa-\xi|\leq2(1+\xi^2)/\sqrt{n+1}$.
Since $\min\{\xi,\kappa\}\geq\alpha\xi$ and
$0<G'(s)=2\varphi(s)\leq2\varphi(\alpha\xi)$ for $s\geq\alpha\xi$,
the mean value theorem gives
\begin{displaymath}
  |G(\xi)-G(\kappa)|
    \leq\frac{4(1+\xi^2)\varphi(\alpha \xi)}{\sqrt{n+1}}.
\end{displaymath}
Since $\sup_{\xi\geq0}(1+\xi^2)\varphi(\alpha\xi)<\infty$,
we obtain $2^{-n-1}m_0=G(\kappa)+O(n^{-1/2})$
uniformly in $\gamma$.
\end{proof}

By~\eqref{eq:normal} and~\eqref{eq:berry} with $\tau=(n+1)(1-\gamma)$,
uniformly for $2\sqrt2-2\leq\gamma\leq1$,
\begin{displaymath}
  2^{-n-1}N(D_n,\gamma D_n)=2^{-n-1}\#V_{n+1}((n+1)(1-\gamma))+O(n^{-1/2}).
\end{displaymath}
By~\eqref{eq:projection},
\begin{displaymath}
  V_{n+1}((n+1)(1-\gamma))
    =\left\{u\in\{-1,1\}^{n+1}\;\middle\vert\;
      \|\Pi(u)-u\|_\infty\leq1-\gamma\right\}.
\end{displaymath}

\begin{proof}[Proof of Corollary~\ref{cor:quantile} and~\eqref{eq:median}]
Fix $0<\delta<1/2$. Let $n\geq2$ and let $m$ be a positive integer with
$\delta\leq \nu=m/2^{n+1}\leq1-\delta$. Put
\begin{displaymath}
  t=\min\left\{i\;\middle\vert\;i\text{ is admissible and }B_{n+1}(i)>m\right\}.
\end{displaymath}
Since $B_{n+1}(n+1)=2^{n+1}>m$, $t$ is well defined.
If $B_{n+1}(j)=m$ for an admissible $j$,
then $j\leq n-1$ and $t=j+2$ by~\eqref{eq:binomial}.
In this case~\eqref{eq:lower} at $j$ gives only
$N(D_n,\gamma D_n)\geq m$ for $0<\gamma<1-\rho_j$, which does not
exclude a covering of $D_n$ by $m$ translates of $\gamma D_n$.

Choose $\beta>0$ depending only on $\delta$ such that $G(\beta)>1-\delta$.
By~\eqref{eq:berry}, for all sufficiently large $n$ depending only on
$\delta$,
\begin{displaymath}
  2^{-n-1}B_{n+1}(1)<\delta
  \quad\text{and}\quad 2^{-n-1}B_{n+1}(\beta\sqrt{n+1})>1-\delta.
\end{displaymath}
Increase the threshold for $n$, if necessary, so that $\beta\sqrt{n+1}\leq n-1$.
Since $B_{n+1}(1)<m<B_{n+1}(\beta\sqrt{n+1})$, \eqref{eq:binomial}
and the minimality of $t$ give $2\leq t\leq\beta\sqrt{n+1}\leq n-1$
and $B_{n+1}(t-2)\leq m<B_{n+1}(t)$.
Applying~\eqref{eq:between} with $\omega=m$, we obtain
\begin{displaymath}
  |G(t/\sqrt{n+1})-\nu|\leq \chi_1/\sqrt{n+1}.
\end{displaymath}
Once $\chi_1/\sqrt{n+1}\leq\delta/2$, both $\nu$ and $G(t/\sqrt{n+1})$
lie in $[\delta/2,1-\delta/2]$. For $s$ in this interval we have
\begin{displaymath}
  0<(G^{-1})'(s)=\frac{1}{2\varphi(G^{-1}(s))}
    \leq\frac{1}{2\varphi(G^{-1}(1-\delta/2))}.
\end{displaymath}
Hence
\begin{displaymath}
  t=\sqrt{n+1}\,G^{-1}(\nu)+O_\delta(1)
   =\sqrt{n+1}\,\Phi^{-1}((1+\nu)/2)+O_\delta(1).
\end{displaymath}
Since $2\leq t\leq\beta\sqrt{n+1}$, we have
\begin{displaymath}
  0\leq\frac{t}{n+1}-\rho_t
   \leq\frac{t}{n+1}-\eps_t
   =\frac{2t(t-1)}{(n+1)(n+1+t)}
   \leq\frac{2\beta^2}{n+1}.
\end{displaymath}
Thus~\eqref{eq:inverse} gives, uniformly in $m$,
\begin{displaymath}
  1-\Gamma_m(D_n)=\frac{t}{n+1}+O_\delta(n^{-1}).
\end{displaymath}
Substitution proves Corollary~\ref{cor:quantile}. Taking $m=2^n$ gives
$\nu=1/2$ and $G^{-1}(\nu)=\zeta$. Formula~\eqref{eq:median} follows from
$(n+1)^{-1/2}=n^{-1/2}+O(n^{-3/2})$.
\end{proof}

For fixed $\gamma\in[2\sqrt2-2,1)$, we have $(1-\gamma)\sqrt{n+1}\to\infty$.
Hence~\eqref{eq:normal} gives $N(D_n,\gamma D_n)\sim2^{n+1}$.

For products of sections, two fixed ratios can give covering numbers
whose quotient grows exponentially. Fix $\gamma\in(0,1)$. Since
$\theta_{d+1}\to1$ and $\zeta>0$, we may choose $d\geq4$ so large that
$\theta_{d+1}>\gamma$ and, by~\eqref{eq:median},
$\gamma'=\Gamma_{2^d}(D_d)<1$. By Theorem~\ref{thm:limit},
$\gamma'\geq\theta_{d+1}>\gamma$.

For each $n\geq d$ write $n=kd+j$ with $j\in\overline{[d-1]}$ and take
$P=D_d^k\times[-1,1]^j$, omitting the cube factor if $j=0$.
Cover each copy of $D_d$ by $2^d$ translates of $\gamma' D_d$.
By~\eqref{eq:volume}, $\gamma'\geq1/2$. Hence, if $j>0$, then $2^j$
translates of $\gamma'[-1,1]^j$ cover $[-1,1]^j$. By~\eqref{eq:many} in
dimension $d$, the argument of~\eqref{eq:gain} applies at ratio $\gamma$. Thus
\begin{displaymath}
  N(P,\gamma' P)\leq 2^{dk}2^j=2^n
  \quad\text{and}\quad N(P,\gamma P)\geq 2^n(3/2)^k.
\end{displaymath}

Finally, $\Gamma_{2^n}(D_n)\leq \Gamma^+(n,2^n)\leq1$ and~\eqref{eq:median} give
\begin{displaymath}
  0\leq 1-\Gamma^+(n,2^n)\leq 1-\Gamma_{2^n}(D_n)
    =\frac{\Phi^{-1}(3/4)}{\sqrt n}+O(n^{-1}).
\end{displaymath}
The order of $1-\Gamma^+(n,2^n)$ remains open. For each $n$,
$\Gamma^+(n,2^n)<1$ is equivalent to Hadwiger's conjectured bound
$c(K)\leq2^n$ for every $K\in\K^n$.


\begin{thebibliography}{99}

\bibitem{AHPZ}
D.~Aiger, S.~Har-Peled, and G.~\v Zu\v zi\'c,
\emph{Hadwiger's covering conjecture in three dimensions},
\href{https://arxiv.org/abs/2611.32334v3}{arXiv:2611.32334v3} (2026).

\bibitem{AS}
S.~Artstein-Avidan and B.~A.~Slomka,
\emph{On weighted covering numbers and the Levi--Hadwiger conjecture},
Israel J. Math. \textbf{209} (2015), 125--155.

\bibitem{BKindex}
K.~Bezdek and M.~A.~Khan,
\emph{On the covering index of convex bodies},
Aequationes Math. \textbf{90} (2016), no.~5, 879--903.

\bibitem{BK}
K.~Bezdek and M.~A.~Khan,
\emph{The geometry of homothetic covering and illumination}, in
\emph{Discrete Geometry and Symmetry} (M.~D.~E.~Conder, A.~Deza,
and A.~Ivi\'c Weiss, eds.), Springer Proc. Math. Stat., vol.~234,
Springer, Cham, 2018, pp.~1--30.

\bibitem{CHW}
F.~Chen, C.~He, and S.~Wu,
\emph{Dimension-free estimates for covering functionals of simplices and
$\ell_p$ balls}, \href{https://arxiv.org/abs/2606.01082v2}{arXiv:2606.01082v2}
(2026).

\bibitem{GM}
I.~Ts.~Gohberg and A.~S.~Markus,
\emph{A problem on covering of convex figures by similar figures},
Izv. Mold. Fil. Akad. Nauk SSSR (1960), no.~10 (76), 87--90 (in Russian).

\bibitem{Gorodzha}
Y.~Gorodzha,
\emph{Fractional illumination and the optimal exponential rate in Hadwiger's
covering conjecture},
\href{https://arxiv.org/abs/2609.23913v1}{arXiv:2609.23913v1} (2026).

\bibitem{Hadwiger}
H.~Hadwiger, \emph{Ungel\"oste Probleme, Nr.~20},
Elem. Math. \textbf{12} (1957), 121.

\bibitem{HMW}
C.~He, H.~Martini, and S.~Wu,
\emph{On covering functionals of convex bodies},
J. Math. Anal. Appl. \textbf{437} (2016), no.~2, 1236--1256.

\bibitem{Lassak}
M.~Lassak, \emph{Covering a plane convex body by four homothetical copies
with the smallest positive ratio},
Geom. Dedicata \textbf{21} (1986), no.~2, 157--167.

\bibitem{Levi}
F.~W.~Levi, \href{https://doi.org/10.1007/BF01900507}{\emph{\"Uberdeckung
eines Eibereiches durch Parallelverschiebung seines offenen Kerns}},
Arch. Math. (Basel) \textbf{6} (1955), 369--370.

\bibitem{LXXZ}
Y.~Lian, Y.~Xia, F.~Xue, and Y.~Zhang,
\emph{On the covering functionals of simplices and cross-polytopes},
Results Math. \textbf{81} (2026), no.~3, Paper No.~82.

\bibitem{MS}
H.~Martini and V.~Soltan, \emph{Combinatorial problems on the illumination
of convex bodies}, Aequationes Math. \textbf{57} (1999), nos.~2--3, 121--152.

\bibitem{Naszodi}
M.~Nasz\'odi, \emph{On the constant of homothety for covering a convex set
with its smaller copies}, Pro Mathematica \textbf{24} (2010), nos.~47--48,
113--119.

\bibitem{RZ}
C.~A.~Rogers and C.~Zong,
\emph{Covering convex bodies by translates of convex bodies},
Mathematika \textbf{44} (1997), no.~1, 215--218.

\bibitem{Vershynin}
R.~Vershynin, \emph{Two friendly proofs of the Berry--Esseen theorem},
\href{https://arxiv.org/abs/2602.06234v2}{arXiv:2602.06234v2} (2026).

\bibitem{WH}
S.~Wu and C.~He, \emph{Covering functionals of polytopes},
Linear Algebra Appl. \textbf{577} (2019), 53--68.

\bibitem{Zong}
C.~Zong, \emph{A quantitative program for Hadwiger's covering conjecture},
Sci. China Math. \textbf{53} (2010), no.~9, 2551--2560.

\end{thebibliography}
\end{document}